\documentclass[11pt]{article}
\usepackage[paperwidth=19.5cm,paperheight=27.1cm,left=2.3cm,right=2.3cm,top=2.5cm,bottom=3.5cm]{geometry}
\usepackage{amsmath,amssymb,amsthm,mathtools,amsfonts,authblk}
\usepackage{epsfig, color, epstopdf}
\usepackage{amssymb,amsmath,amsthm,latexsym,lineno}
\usepackage{graphicx,graphics,amsfonts,indentfirst}
\usepackage{mathrsfs,eufrak, bbm, dsfont,yfonts,tikz}

\usepackage[sort, noadjust]{cite}
\usepackage[colorlinks=true,linkcolor=blue,citecolor=blue,urlcolor=blue]{hyperref}
\hypersetup{pdftitle={Log-concavity of chromatic coefficients via broken-circuit forests},pdfauthor={}}
\allowdisplaybreaks[2]
\numberwithin{equation}{section}
\newtheorem{theorem}{Theorem}
\newtheorem{proposition}[theorem]{Proposition}
\newtheorem{lemma}[theorem]{Lemma}

\newcommand{\cP}{\mathcal P}
\allowdisplaybreaks

\usepackage{enumitem}

\newcommand \equ[2]
{
	\begin{equation}\label{#1}
		#2
	\end{equation}
}

\newcommand \aln[2]
{
	\begin{align}\label{#1}
		#2
	\end{align}
}

\usepackage{color}

\def \E{{\cal E}}
\def \O{{\cal O}}
\def \C{{\cal C}}
\def \T{{\cal T}}
\def \F{{\cal F}}

\newcommand{\N}{\mathbb N}
\newcommand{\R}{\mathbb R}
\def \nbroken {{\mathscr {N}}\hspace{-0.15 cm}{\mathscr {B}}}
\def \nbrokene {{\mathscr {N}}\hspace{-0.15 cm}{\mathscr {B}}^{e_0}}

\begin{document}

	\title{A graph-theoretic proof of
		the strict log-concavity of chromatic coefficients}
	
	\author[1\thanks{Corresponding author. Email:
		meiqiaozhang95@163.com and meiqiaozhang@xmu.edu.cn.}]{Meiqiao Zhang}
	
	\author[2\thanks{Email: fengming.dong@nie.edu.sg 
		and donggraph@163.com.}
	]{Fengming Dong}
	
	\affil[1]{\small School of Mathematical Sciences, Xiamen  University, China}

	\affil[2]{\small
		National Institute of Education,
		Nanyang Technological University, 
		Singapore}

	\date{}

\maketitle
\vspace{-2\baselineskip}

\begin{abstract}
We give a graph-theoretic proof that the absolute values of the coefficients of the chromatic polynomial form a strictly log-concave sequence. This is Hoggar's conjecture, which strengthens Read's unimodality conjecture and was first proved by Huh using algebraic geometry. 
\end{abstract}




\section{Introduction}
In this paper, all graphs are assumed to be simple and of order at least one  unless otherwise specified.
For any graph $G$, denote by $V(G)$, $E(G)$ and $c(G)$ the vertex set, the edge set and the number of  components of $G$, respectively. Let $R(G)=|V(G)|-c(G)$. 
We say that $G$ is \textit{empty} if $|E(G)|=0$, 
and \textit{non-empty} otherwise.
For any $S\subseteq V(G)$, denote by $G[S]$ the subgraph of $G$ induced by $S$.
For any $A\subseteq E(G)$, denote by $G\langle A\rangle$ the spanning subgraph of $G$ with edge set $A$. 
For any $x\in V(G)$, denote by $E_G(x)$ the set of edges incident with $x$ in $G$,
and by $N_G(x)$ 
the set of vertices 
adjacent to $x$ 
in $G$.
For any $f\in E(G)$, denote by $G-f$ the graph obtained from $G$ by deleting the edge $f$.
For any two distinct 
vertices $x,y\in V(G)$
such that $xy\notin E(G)$, let $G+xy$ be the graph obtained from $G$ by adding the edge $xy$. 
Let $\N$ and $\R$ denote the sets of positive integers and real numbers, respectively. 
A vertex labelling and an edge labelling of $G$ are functions
from $V(G)$ and $E(G)$ to $\R$, respectively.

Let $G$ be a graph of order $n\ge1$. In 1912, Birkhoff~\cite{birk} introduced the \textit{chromatic polynomial} $P_G(q)$ of $G$ as a tool for attacking the Four-Color Conjecture. 
Since then, the chromatic polynomial has become a central
object of study in graph theory due to its rich combinatorial
and algebraic properties~\cite{birk, birk2, dong1, DKT, Jackson2015, Read, rea2}.
In particular, using the deletion-contraction formula of chromatic polynomials, one can easily deduce the following expansion formula of $P_G(q)$
\equ{se1-e1}
{
 P_G(q)=\sum_{i=0}^{R(G)}(-1)^i a_i(G) q^{n-i},
}
where $a_i(G)$ is a positive integer 
for each $i=0,1,\ldots,R(G)$.
The sequence $(a_i(G))_{i=0}^{R(G)}$ has attracted considerable attention and has been extensively studied.

For any $\ell\in\N$, a finite sequence $(a_0,a_1,\ldots,a_\ell)$ of nonnegative
numbers is \textit{log-concave} if
$
a_k^2\ge a_{k-1}a_{k+1}$ for all $1\le k\le \ell-1$, is \textit{strictly log-concave} if
$
a_k^2>a_{k-1}a_{k+1}$ for all $1\le k\le \ell-1$, and is \textit{unimodal} if there exists $0\le k\le\ell$ such that
$a_0\le \cdots\le a_k\ge\cdots\ge a_\ell.$ 
Obviously, a strictly log-concave sequence is log-concave, and a log-concave sequence with no internal zeros is unimodal. 
In 1968, Read~\cite{Read} conjectured that the sequence $(a_i(G))_{i=0}^{R(G)}$ is unimodal, while Hoggar~\cite{Hoggar} subsequently conjectured in 1974 that the sequence satisfies the stronger property of strict log-concavity. These conjectures were resolved by Huh, who first established log-concavity  in 2012~\cite{Huh} and subsequently strict log-concavity in 2015~\cite{HuhStrict}, using methods from algebraic geometry.

\begin{theorem}
[\cite{HuhStrict}]
\label{thm:main}
Let $G$ be a graph with $R(G)\ge 2$. Then 
$a_i(G)^2>a_{i-1}(G)a_{i+1}(G)$ for all $1\le i\le R(G)-1$.
\end{theorem}

In this paper, we give a graph-theoretic proof of Theorem~\ref{thm:main} by exploiting the combinatorial 
structure underlying Whitney's broken cycle theorem.

In Section~\ref{sec2}, we present preliminary results, especially Proposition~\ref{pr:reduc}, to reduce Theorem~\ref{thm:main} to establishing the strict log-concavity
of a sequence enumerating certain spanning forests of $G$.
In Sections~\ref{sec3-1}--\ref{sec4}, we introduce connected
partitions and merger graphs to compare the counts of such
forests with consecutive numbers of components, thereby further
reducing the proof of Theorem~\ref{thm:main} to that of
Proposition~\ref{lem:rank}.
Finally, we establish Proposition~\ref{lem:rank} by induction in Section~\ref{sec5}, thus completing 
the proof of Theorem~\ref{thm:main}.

\section{Preliminaries
\label{sec2}}
In this section, we present several preliminary results based on Whitney's broken cycle theorem and graph partitions.

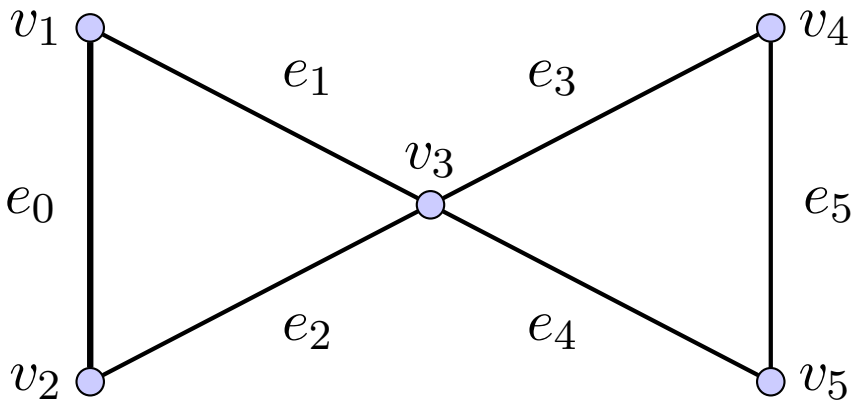
\begin{figure}[!ht]
	\centering
	\providecommand{\tikzp}[2]{\begin{tikzpicture}[scale=#1]#2\end{tikzpicture}}
	\tikzstyle{cblue}=[circle,draw,thin,fill=blue!20,scale=0.5]
	\tikzp{1}{
		\foreach \place/\y in {{(-2.25,1.17)/1},{(-2.25,-1.17)/2},
			{(0,0)/3},{(2.25,1.17)/4},{(2.25,-1.17)/5}}
		\node[cblue] (b\y) at \place {};
		\foreach \y/\where in {1/east,2/east,3/south,4/west,5/west}
		\node[anchor=\where,inner sep=5pt] at (b\y) {$v_{\y}$};
		\draw[very thick] (b1) -- node[left=2pt]        {$e_0$} (b2);
		\draw[thick]      (b1) -- node[above right=0pt] {$e_1$} (b3);
		\draw[thick]      (b2) -- node[below right=0pt] {$e_2$} (b3);
		\draw[thick]      (b3) -- node[above left=0pt]  {$e_3$} (b4);
		\draw[thick]      (b3) -- node[below left=0pt]  {$e_4$} (b5);
		\draw[thick]      (b4) -- node[right=2pt]       {$e_5$} (b5);
	}
	\caption{The butterfly graph $G$ with $\eta(e_i)=i+1$ for $0\le i\le5$}
	\label{fig:bfly-G}
\end{figure}

Throughout this article, assume that $G$ is a graph of order $n\ge 1$, and 
$\eta: E(G)\to \N$ is an injective edge labelling of $G$ when $G$ is non-empty.
 Let $\nbroken(G)= \nbroken_0(G)=\{\emptyset\}$ if $G$ is empty. Otherwise, we define a \textit{broken cycle} of $G$ with respect to $\eta$ as the edge set $E(C)\setminus \{e\}$
	for some cycle $C$ in $G$, where $e$ is the edge on $C$ 
with the smallest $\eta$-value in $E(C)$.
For example, for the graph $G$ as shown in Figure~\ref{fig:bfly-G} with the given $\eta$, there are two broken cycles $B_1=\{e_1,e_2\}$ and $ B_2=\{e_4,e_5\}$.

Denote by $\nbroken(G)$ the set of edge sets in $G$ containing no broken cycles of $G$ with respect to $\eta$. For  any $F\in \nbroken(G)$, it is clear that $G\langle F\rangle$ contains no cycles, implying that $G\langle F\rangle$ is a forest. Thus $0\le |F|\le R(G)$. For each $0\le i\le R(G)$, let $\nbroken_i(G)=\{F\in \nbroken(G): |F|=i\}$. For example, for the graph $G$ as shown in Figure~\ref{fig:bfly-G} with the given $\eta$, $R(G)=4$ and  $(|\nbroken_i(G)|)_{i=0}^4=(1,6,13,12,4)$.
Also, note that the above-mentioned notation is  consistent with the case when $G$ is empty, for which $R(G)=0$.

Whitney~\cite{Whitney} established the following result, known as \textit{Whitney's broken cycle theorem}.

\begin{theorem}
	[\cite{Whitney}]
\label{th2-1}
Let $G$ be a graph of order $n$. Then $|\nbroken_i(G)|=a_i(G)$ for each $0\le i\le R(G)$. 
\end{theorem}

Theorem~\ref{th2-1} and (\ref{se1-e1}) together indicate that the value of $|\nbroken_i(G)|$ is independent of the choice of $\eta$ for all $0\le i\le R(G)$. 

Also, throughout this article, suppose that $e_0=uv$ is the edge in $G$ with the smallest $\eta$-value when $G$ is non-empty.
Now assume that $G$ is non-empty. Let $\nbrokene(G)=\{F\in \nbroken(G): e_0\notin F\}$ and $\nbrokene_i(G)=\{F\in \nbroken_i(G): e_0\notin F\}$ for each $0\le i\le R(G)$. Then for each $F\in \nbrokene(G)$, $u$ and $v$ lie in different components of $G\langle F\rangle$. Otherwise, a path in $G\langle F\rangle$ joining $u$ and $v$ would induce a broken cycle as $e_0$ has the smallest $\eta$-value. Consequently, $c(G\langle F\rangle)\ge c(G)+1$, which implies that $0\le |F|\le R(G)-1$. 
Let $b_{-1}(G)=0$, and let $b_i(G)=|\nbrokene_i(G)|$ for each $0\le i\le R(G)$. Then $b_{R(G)}(G)=0$, 
and the graph $G$ as shown in Figure~\ref{fig:bfly-G} has $(b_i(G))_{i=-1}^4
=(0,1,5,8,4,0)$ under the given $\eta$.
Further, the following lemma establishes properties of $b_i(G)$ for $-1\le i\le R(G)$.

\begin{lemma}\label{se2-le1}
Let $G$ be a non-empty graph. Then the following statements are true.
\begin{enumerate}
\item For each $0\le i\le R(G)$,  $a_i(G)=b_i(G)+b_{i-1}(G)$.
\item For each $-1\le i\le R(G)$, $b_i(G)$ is well-defined and independent of the choice of $\eta$.
\item $b_{-1}(G)=b_{R(G)}(G)=0$, and $b_i(G)>0$ for each $0\le i\le R(G)-1$.
\end{enumerate}
\end{lemma}

\begin{proof}
We first prove (i). Since $\nbroken_0(G)=\{\emptyset\}$, it is clear that $a_0(G)=b_0(G)=1$. 
As $b_{-1}(G)=0$, 
(i) is proven when $i=0$. 

Now suppose $1\le i\le R(G)$. Then $a_i(G)-b_i(G)=|\nbroken_i(G)\setminus \nbrokene_i(G)|=|\{F\in\nbroken_i(G): e_0\in F\}|$. For each $F\in \nbroken_i(G)$ with $e_0\in F$, $F\setminus \{e_0\}$ is clearly in $\nbrokene_{i-1}(G)$. 
Moreover, for each $F'\in \nbrokene_{i-1}(G)$, 
as the two ends of $e_0$ 
	are in different components
	of $G\langle F'\rangle$, 
	$F'\cup \{e_0\}$ is a forest.
We claim that $F'\cup \{e_0\}$ 
belongs to $\nbroken_i(G)$. 
Otherwise, $F'\cup \{e_0\}$ contains a broken cycle $B=E(C)\setminus\{f\}$, where $C$ is a cycle and $f$ is the edge in $C$ with the smallest $\eta$-value. Since $F'\in \nbrokene_{i-1}(G)$, we have $e_0\in B$, $e_0\neq f$, and $\eta(f)<\eta(e_0)$, a contradiction to the assumption of $e_0$. Hence $|\{F\in\nbroken_i(G): e_0\in F\}|=b_{i-1}(G)$. (i) is proven.

Next we prove (ii).  
It is known that $b_{-1}(G)=b_{R(G)}(G)=0$. 
By (i), for each 
$0\le i\le R(G)-1$, 
$$
b_i(G)=\sum_{j=0}^{i}(-1)^{i-j}
a_j(G),
$$
where $a_j(G)$ is independent of the choice of $\eta$.
Thus, $b_i(G)$ is well-defined and independent of the choice of $\eta$.
Hence (ii) is proven.

For (iii), it remains to show that $b_i(G)>0$ for all $0\le i\le R(G)-1$. 
We know from (i) that $b_{R(G)-1}(G)
=b_{R(G)-1}(G)+b_{R(G)}(G)
=a_{R(G)}(G)>0$.
Let $F\in\nbrokene_{R(G)-1}(G)$. Then for each $0\le i\le R(G)-1$, any $i$-subset of $F$ is an element in $\nbrokene_{i}(G)$, which implies that $b_i(G)>0$. 
\end{proof}

Next, we shall show that Theorem~\ref{thm:main} follows if $ b_i(G)^2>b_{i-1}(G)b_{i+1}(G)$ for all $0\le i\le R(G)-1$.

\begin{proposition}
\label{pr:reduc}
Let $G$ be a graph with $R(G)\ge 2$.
If $ b_i(G)^2>b_{i-1}(G)b_{i+1}(G)$ for all $0\le i\le R(G)-1$, then $a_j(G)^2>a_{j-1}(G)a_{j+1}(G)$ for all $1\le j\le R(G)-1$.
\end{proposition}

\begin{proof}
Since $R(G)\ge 2$, $G$ is non-empty. Then
by Lemma~\ref{se2-le1}(ii), 
$b_i(G)$ is well-defined for 
each integer $i$ with $-1\le i\le R(G)$.

Let $1\le j\le R(G)-1$. By the given conditions and Lemma~\ref{se2-le1}(i) and (iii), 
\begin{align*}
 b_j(G) a_j(G)-b_{j-1}(G)a_{j+1}(G)&=b_j(G)^2-b_{j-1}(G)b_{j+1}(G)>0,\\
 b_{j-1}(G)a_j(G)-b_j(G) a_{j-1}(G)&=b_{j-1}(G)^2-b_{j-2}(G)b_j(G)>0 .
\end{align*}
Since $a_j(G),a_{j-1}(G)>0$ and 
Lemma~\ref{se2-le1}(iii) implies that $b_{j-1}(G)>0$, we further have
$$
 \frac{a_{j+1}(G)}{a_j(G)}<\frac{b_j(G)}{b_{j-1}(G)}<\frac{a_j(G)}{a_{j-1}(G)}.
$$
The proof is complete.
\end{proof}

By Lemma~\ref{se2-le1}(iii),
$ b_i(G)^2>0=b_{i-1}(G)b_{i+1}(G)$ for $i=0$ and $i=R(G)-1$.
Thus, 
by Proposition~\ref{pr:reduc}, it suffices to establish the inequalities $ b_i(G)^2>b_{i-1}(G)b_{i+1}(G)$ for all $1\le i\le R(G)-2$.
To this end, we develop further tools in the next two sections
and return to these inequalities in Section~\ref{sec4}.

\section{Connected partitions
\label{sec3-1}}
In this section, we introduce some terminology for a more detailed analysis of graph partitions.

For any unordered partition $\lambda=\{\lambda_1,\lambda_2, \dots,\lambda_s\}$ of $V(G)$ with $s$ parts, let $G_\lambda$ be the disjoint union of $G[\lambda_i]$ for $i=1,2,\dots,s$. 
We call $\lambda$ \emph{connected} if $G[\lambda_i]$ is connected for all $i=1,2,\dots,s$. 
For example, for the graph $G$ as shown in Figure~\ref{fig:bfly-G}, $\{\{v_1,v_2\},\{v_3,v_4,v_5\}\}$ is a connected partition of $V(G)$ while $\{\{v_1,v_4,v_5\},\{v_2,v_3\}\}$ is not.
Denote by $\cP(G)$ the set of connected partitions of $G$, and by $\cP_i(G)$ the set of partitions $\lambda\in \cP(G)$ with $n-i$ parts for each $0\le i\le R(G)$. 
Then for any $0\le i\le R(G)$,
$\cP_i(G)\neq \emptyset$ and
$R(G_\lambda)=i$ for each 
$\lambda\in \cP_i(G)$, 
and $\cP(G)=\cup_{i=0}^{R(G)}\cP_i(G)$ as $c(G)\le c(G_\lambda)\le n$ for any $\lambda\in\cP(G)$.

Further, whenever $E(G_\lambda)\ne\emptyset$, we assume
that $G_\lambda$ inherits its edge labelling
$\eta|_{G_\lambda}$ from $G$, where $\eta|_{G_\lambda}$
is the restriction of $\eta$ to $E(G_\lambda)$.
Then the numbers $a_i(G_\lambda)$ are well-defined for all $0\le i\le R(G_\lambda)$, and the numbers $b_j(G_\lambda)$ are well-defined
 for all $-1\le j\le R(G_\lambda)$ when $|E(G_\lambda)|>0$, 
 and all of $a_i(G_\lambda)$
 and $b_j(G_\lambda)$ are independent of the choice of $\eta$.
Moreover, let $\T_\lambda(G)$ be the set of $F\in  \nbroken(G)$ such that the vertex sets of the components in $G\langle F\rangle$ are precisely $\lambda_1,\lambda_2, \dots,\lambda_s$. 
Since all broken cycles $B$ of $G$ with $B\subseteq E(G_\lambda)$ are exactly
the broken cycles in $G_\lambda$, $\T_\lambda(G)$ is clearly the same as $\nbroken_{R(G_\lambda)}(G_\lambda)$ with respect to $\eta|_{G_\lambda}$, which implies that $|\T_\lambda(G)|=|\nbroken_{R(G_\lambda)}(G_\lambda)|>0$ 
and that $|\T_\lambda(G)|$ is also independent of the choice of $\eta$.
Note that  $\T_\lambda(G)=\{\emptyset\}$ when $G_\lambda$ is empty.
Also, we establish some further properties
of $|\T_\lambda(G)|$ in the following lemma.

\begin{lemma}\label{lem5}
Let $G$ be a graph.
\begin{enumerate}
\item  For all $0\le i\le R(G)$, $a_i(G)
=\sum\limits_{\lambda\in\cP_i(G)}
|\T_\lambda (G)|$.
\item Suppose $\lambda\in \cP_{j+1}(G)$, where $j\ge 0$. Then $b_{j+1}(G_\lambda)=0$, and $b_j(G_\lambda)=a_{j+1}(G_\lambda)=|\T_\lambda(G)|>0$.
\end{enumerate}
\end{lemma}

\begin{proof}
For any $0\le i\le R(G)$, since each element $F\in \nbroken_i(G)$ is the edge set of a spanning forest of $G$ with $i$ edges, there is a bijection between $\nbroken_i(G)$ and $\{(\lambda, T): \lambda \in \cP_i(G), T\in \T_\lambda(G)\}$.
Then Theorem~\ref{th2-1} implies that $$a_i(G)=|\nbroken_i(G)|=\sum_{\lambda\in\cP_i(G)}|\T_\lambda (G)|.$$ 

For (ii), any $\lambda \in \cP_{j+1}(G)$ has
$|E(G_\lambda)|\ge R(G_\lambda)= j+1>0$.
Lemma~\ref{se2-le1}(iii) gives $b_{j+1}(G_\lambda)=b_{R(G_\lambda)}(G_\lambda)=0.$
Then by Lemma~\ref{se2-le1}(i), \[b_{j}(G_\lambda)=b_{j+1}(G_\lambda)+b_{j}(G_\lambda)=a_{j+1}(G_\lambda)=|\nbroken_{R(G_\lambda)}(G_\lambda)|=|\T_\lambda(G)|>0.\qedhere\]
\end{proof}

Next, we focus on the relationships between
connected partitions.
For any $\lambda,\mu\in \cP(G)$, we write $\lambda\le\mu$ if every component of $G_\lambda$ is contained in a component of $G_\mu$.
Moreover,  if $\lambda\le \mu$ and $c(G_\lambda)=c(G_\mu)+1$, we write $\lambda\to\mu$, and say $\mu$ is
a \emph{successor} of $\lambda$ and $\lambda$ is a \textit{predecessor} of $\mu$ in $G$. 
Then it is clear that $\mu$ can be
obtained from $\lambda$ by merging two of its parts into one if $\lambda\to\mu$. For example, $\{\{v_1,v_2\},\{v_3\}, \{v_4,v_5\}\}\to\{\{v_1,v_2\},\{v_3,v_4,v_5\}\}$ for the graph $G$ as shown in Figure~\ref{fig:bfly-G}.

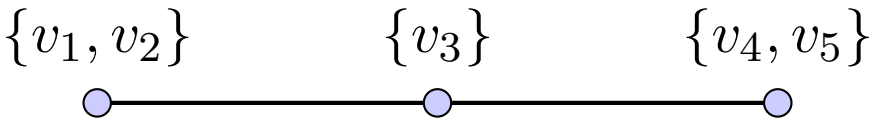
\begin{figure}[!ht]
	\centering
	\providecommand{\tikzp}[2]{%
		\begin{tikzpicture}[scale=#1]#2\end{tikzpicture}}
	\tikzstyle{cblue}=[circle,draw,thin,fill=blue!20,scale=0.5]
	\tikzp{1}{
		\foreach \place/\y in {{(-2.25,0)/1},{(0,0)/2},
			{(2.25,0)/3}}
		\node[cblue] (b\y) at \place {};
		
		\draw[thick] (b1) -- (b2) -- (b3);
		
		\node[above=3pt] at (b1) {$\{v_1,v_2\}$};
		\node[above=3pt] at (b2) {$\{v_3\}$};
		\node[above=3pt] at (b3) {$\{v_4,v_5\}$};
	}
	\caption{The quotient graph $D_\lambda(G)$ for
		$\lambda=\{\{v_1,v_2\},\{v_3\},\{v_4,v_5\}\}$}
	\label{fig:bfly-quotient}
\end{figure}

For each $\lambda=\{\lambda_1,\lambda_2,\dots,\lambda_s\}\in \cP(G)$, define the \emph{quotient graph} $D_\lambda(G)$ to be the simple graph with vertex set $\{\lambda_1,\lambda_2,\dots,\lambda_s\}$, where $\lambda_i\lambda_j\in E(D_\lambda(G))$ if and only if there is an edge in $G$ with one end in $\lambda_i$ and the other one in $\lambda_j$. Let $d_\lambda(G)=|E(D_\lambda(G))|$. Then $\lambda$ has exactly  $d_\lambda(G)$
successors in $G$.  
For example, for the graph $G$ as shown in Figure~\ref{fig:bfly-G} with $\lambda=\{\{v_1,v_2\},\{v_3\}, \{v_4,v_5\}\}$, the quotient graph $D_\lambda(G)$ is given in Figure~\ref{fig:bfly-quotient}.

Now assume that $G$ is non-empty.
Recall that for each $F\in\nbrokene(G)$,
the two ends $u$ and $v$
of $e_0$
 lie in different components of $G\langle F\rangle$. We shall specify below the connected partitions induced by such edge sets. 
For any $\lambda\in \cP(G)$, we say $\lambda $ is \emph{open} if $u$ and $v$ lie in different components of $G_\lambda$,
and \emph{closed} otherwise.
For example, for the graph $G$ as shown in Figure~\ref{fig:bfly-G}, $\{\{v_1\},\{v_2,v_3,v_5\},\{v_4\}\}$ is open and $\{\{v_1,v_2,v_3,v_4\},\{v_5\}\}$ is closed.

 For each $0\le i\le R(G)$, denote by $\mathcal O_i(G)$ and $\mathcal C_i(G)$ the sets of open and closed partitions in $\cP_i(G)$, respectively. 
It is clear that every successor of a closed connected partition is closed and connected.
On the other hand, for any $0\le i\le R(G)-1$, each $\mu\in \mathcal O_i(G)$ has one closed successor in $\C_{i+1}(G)$, denoted by $\mu^+$, and $d_\mu(G)-1$ open successors in $G$.
Moreover, for $0\le i\le R(G)-1$, since $ |\nbrokene_i(G)|=b_i(G)>0$ by Lemma~\ref{se2-le1}(iii), there exists an element in $\nbrokene_i(G)$ that induces an element in $\O_i(G)$, which implies that $\O_i(G)\ne \emptyset$ and $
\C_{i+1}(G)\neq\emptyset$.
The following lemma reveals further properties of the elements in these sets.

\begin{lemma}\label{lem6}
Let $G$ be a non-empty graph.
For any $0\le i\le R(G)-1$,
\begin{enumerate}
\item 
$\sum\limits_{\lambda\in\mathcal O_i(G)}|\T_\lambda(G)|=b_i(G)$, and 

\item 
 $ \sum\limits_{
 	\lambda\in\mathcal O_i(G)
 	\atop 
 	\lambda^+=\mu}
 |\T_\lambda(G)|=|\T_\mu(G)|$
 for any $\mu \in\mathcal C_{i+1}(G)$.
\end{enumerate}
\end{lemma}

\begin{proof}
For any $0\le i\le R(G)-1$, since $u$ and $v$ lie in different components of $G\langle F\rangle$ for each $F\in\nbrokene(G)$, there is a bijection between $\nbrokene_i(G)$ and $\{(\lambda, T): \lambda \in \O_i(G), T\in \T_\lambda(G)\}$.
Then clearly, $$b_i(G)=|\nbrokene_i(G)|=\sum_{\lambda\in\O_i(G)}|\T_\lambda (G)|.$$ 


For (ii), any $\mu\in \C_{i+1}(G)$ has $R(G_\mu)=i+1$.  Then by (i) and Lemma~\ref{lem5}(ii),
\aln{eqqqq}{|\T_\mu(G)|=a_{i+1}(G_\mu)=b_{i}(G_\mu)=\sum_{\lambda \in\O_{i}(G_\mu)}|\T_\lambda  (G_\mu)|.}

Since $\mu \in \C_{i+1}(G)$, $e_0$ is also the edge in $G_\mu$ with the smallest $\eta|_{G_\mu}$-value, which implies that $\O_{i}(G_\mu)\subseteq \O_{i}(G)$.
Then it is clear that $\lambda \in\O_{i}(G_\mu)$ if and only if $\lambda\in \O_{i}(G)$ and $\mu=\lambda ^+$.
 Moreover, when $\lambda \le \mu$, it is obvious that $(G_\mu)_{\lambda }= G_\lambda $, implying that $|\T_\lambda  (G_\mu)|=|\T_\lambda  (G)|$. Hence (ii) follows from (\ref{eqqqq}).
\end{proof}

\section{Merger graphs
\label{sec3}}

In this section, we consider the relationships between elements of $\cP_i(G)$ and $\cP_{i+1}(G)$ for all $0\le i\le R(G)-1$ by introducing merger graphs, and then discuss the subgraphs of merger graphs induced by open connected partitions.

\begin{figure}[!ht]
 	\centering
 	\providecommand{\tikzp}[2]{%
 		\begin{center}
 			\begin{tikzpicture}[scale=#1]
 				#2
 			\end{tikzpicture}
 		\end{center}%
 	}
 	\pgfmathsetmacro{\bflyscale}{\linewidth/(25.4cm)}
 	\tikzstyle{cblue}=[circle,draw,thin,fill=blue!20,scale=0.5]
 	\tikzstyle{partbox}=[draw=black!55,line width=.35pt,rounded corners=2.6pt,fill=white]
 	\tikzstyle{inside}=[draw=black,line width=.65pt]
 	\tikzstyle{merge}=[draw=black,line width=.44pt,line cap=round]
 	\newcommand{\bflypart}[4]{%
 		\begin{scope}[shift={(#2,{#3*3.875})}]
 			\draw[partbox] (-.915,-.925) rectangle (.915,.925);
 			\coordinate (#1) at (0,{-#3*.925});
 			\foreach \place/\y in {{(-.58,.405)/1},{(-.58,-.405)/2},
 				{(0,0)/3},{(.58,.405)/4},{(.58,-.405)/5}}
 			\node[cblue] (#1b\y) at \place {};
 			\foreach \y/\where in {1/south,2/north,4/south,5/north}
 			\node[anchor=\where,inner sep=3.7pt,font=\small]
 			at (#1b\y) {$v_{\y}$};
 			\node[anchor=south,inner sep=5.2pt,font=\small] at (#1b3) {$v_3$};
 			\foreach \u/\v in {#4}
 			\draw[inside] (#1b\u) -- (#1b\v);
 		\end{scope}%
 	}
 	\newcommand{\bflyedge}[4]{%
 		\draw[merge] ([xshift=#3cm]L#1) -- ([xshift=#4cm]U#2);
 	}
 	\tikzp{\bflyscale}{
 		\begin{scope}[transform shape]
 			\node at (-12.8,3.875) {$\mathcal P_2(G)$};
 			\bflypart{L1}{-10.65}{1}{1/2,1/3,2/3}
 			\bflypart{L2}{-8.52}{1}{1/2,3/4}
 			\bflypart{L3}{-6.39}{1}{1/2,3/5}
 			\bflypart{L4}{-4.26}{1}{1/2,4/5}
 			\bflypart{L5}{-2.13}{1}{1/3,3/4}
 			\bflypart{L6}{0}{1}{1/3,3/5}
 			\bflypart{L7}{2.13}{1}{1/3,4/5}
 			\bflypart{L8}{4.26}{1}{2/3,3/4}
 			\bflypart{L9}{6.39}{1}{2/3,3/5}
 			\bflypart{L10}{8.52}{1}{2/3,4/5}
 			\bflypart{L11}{10.65}{1}{3/4,3/5,4/5}
 			\node at (-12.8,-3.875) {$\mathcal P_3(G)$};
 			\bflypart{U1}{-10.65}{-1}{1/2,1/3,2/3,3/4}
 			\bflypart{U2}{-6.39}{-1}{1/2,1/3,2/3,3/5}
 			\bflypart{U3}{-2.13}{-1}{1/2,1/3,2/3,4/5}
 			\bflypart{U4}{2.13}{-1}{1/2,3/4,3/5,4/5}
 			\bflypart{U5}{6.39}{-1}{1/3,3/4,3/5,4/5}
 			\bflypart{U6}{10.65}{-1}{2/3,3/4,3/5,4/5}
 			\bflyedge{1}{1}{-0.62}{-0.62}
 			\bflyedge{1}{1}{-0.44}{-0.44}
 			\bflyedge{2}{1}{-0.25}{-0.1}
 			\bflyedge{5}{1}{-0.35}{0.32}
 			\bflyedge{8}{1}{-0.07}{0.68}
 			\bflyedge{1}{2}{-0.1}{-0.63}
 			\bflyedge{1}{2}{0.1}{-0.43}
 			\bflyedge{3}{2}{-0.35}{-0.14}
 			\bflyedge{6}{2}{-0.49}{0.14}
 			\bflyedge{9}{2}{-0.23}{0.58}
 			\bflyedge{1}{3}{0.41}{-0.65}
 			\bflyedge{1}{3}{0.65}{-0.41}
 			\bflyedge{4}{3}{-0.37}{-0.12}
 			\bflyedge{7}{3}{-0.35}{0.26}
 			\bflyedge{10}{3}{-0.21}{0.64}
 			\bflyedge{2}{4}{0.49}{-0.44}
 			\bflyedge{3}{4}{0.21}{-0.16}
 			\bflyedge{4}{4}{0.27}{0.12}
 			\bflyedge{11}{4}{-0.65}{0.41}
 			\bflyedge{11}{4}{-0.41}{0.65}
 			\bflyedge{5}{5}{0.27}{-0.56}
 			\bflyedge{6}{5}{0.23}{-0.26}
 			\bflyedge{7}{5}{0.31}{0.1}
 			\bflyedge{11}{5}{-0.1}{0.43}
 			\bflyedge{11}{5}{0.1}{0.63}
 			\bflyedge{8}{6}{0.19}{-0.68}
 			\bflyedge{9}{6}{0.25}{-0.26}
 			\bflyedge{10}{6}{0.25}{0.04}
 			\bflyedge{11}{6}{0.44}{0.44}
 			\bflyedge{11}{6}{0.62}{0.62}
 		\end{scope}
 	}
 	\caption{The merger graph $M_2(G)$ of the butterfly graph $G$, where each vertex $\lambda$ is represented by the graph $G_\lambda$}
 	\label{fig:butterfly-M2}
 \end{figure}
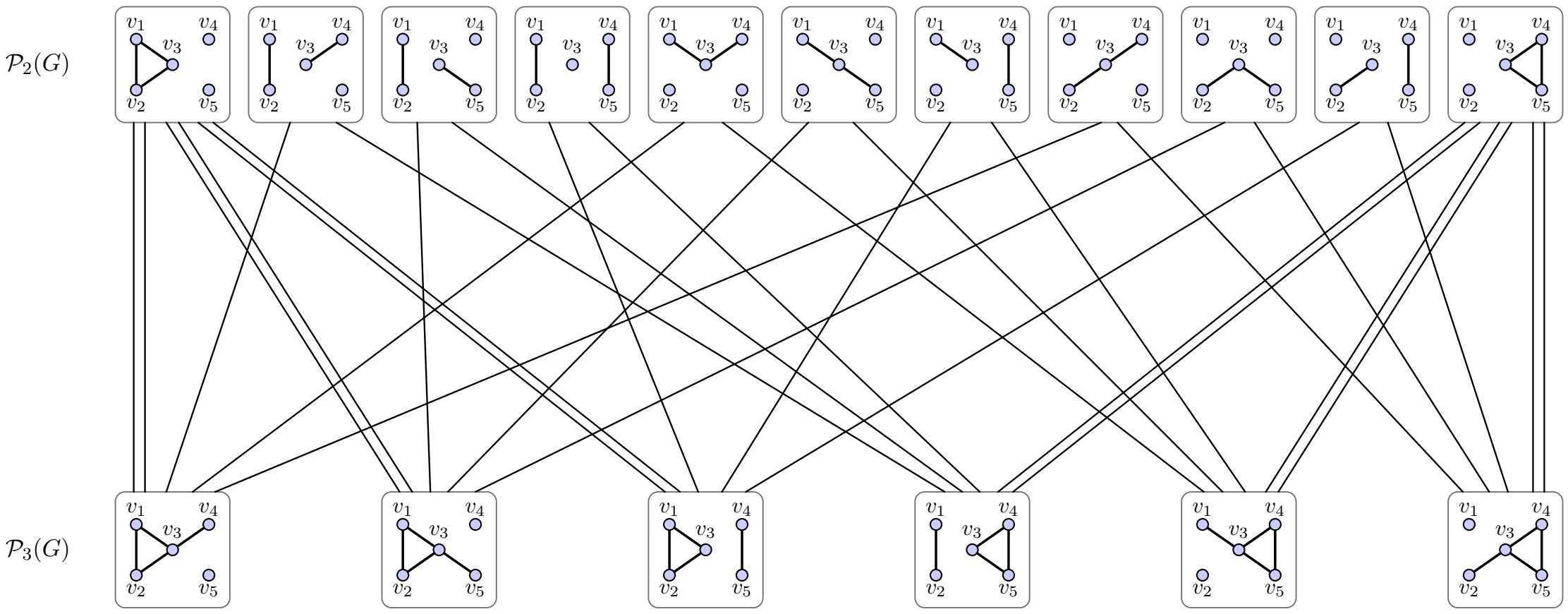

For each $0\le i\le R(G)-1$, let the \textit{merger graph} $M_i(G)$ be the bipartite multigraph with vertex set $\mathcal P_i(G)\cup \mathcal P_{i+1}(G)$, 
in which $\lambda\in \mathcal P_i(G)$
and $\mu\in \mathcal P_{i+1}(G)$ are joined by $|\T_\lambda(G)|$
parallel edges
if $\lambda \to \mu$, and are non-adjacent otherwise.
Then it is clear that any $\lambda\in \mathcal P_i(G)$ has exactly $|\T_\lambda(G)|$
 parallel edges to each of its $d_\lambda(G)$ neighbours in $M_i(G)$.
 For example, $M_2(G)$ for the graph $G$ as shown in Figure~\ref{fig:bfly-G} is given in Figure~\ref{fig:butterfly-M2}.

Further, assuming that $G$ is non-empty, let $H_i(G)$ be the subgraph of $M_i(G)$ induced by $\mathcal O_i(G)\cup\mathcal O_{i+1}(G)$ for each $0\le i\le R(G)-2$. We shall analyze the structure of $M_i(G)$ by studying $H_i(G)$.

\begin{lemma}\label{se4-l1}
Let $G$ be a graph with $R(G)\ge 2$, and let $0\le i\le R(G)-2$. Then
\begin{enumerate}
	\item 
 $d_\lambda(G)\ge 2$ for each $\lambda \in \O_i(G)$; and
 \item
$H_i(G)$ is connected.
\end{enumerate} 
\end{lemma}

\begin{proof}
Since $R(G)\ge 2$, $G$ is non-empty.
Fix $0\le i\le R(G)-2$. Then $\O_{i}(G)\neq \emptyset$ and 
$\O_{i+1}(G)\neq \emptyset$.

	(i).
For each $\lambda\in \O_i(G)$, $G_\lambda$ has $n-i\ge n-R(G)+2=c(G)+2$ components. Then $G_\lambda+e_0$ has at least $c(G)+1$ components, which implies that there exists $f\in E(G)$ joining two distinct components of $G_\lambda+e_0$. Thus, $G_\lambda+f$ induces a neighbour of $\lambda$ in $\O_{i+1}(G)\subseteq V(H_i(G))$. 
Since $\lambda$ has exactly $d_\lambda(G)-1$ open successors in $\cP_{i+1}(G)$, we have $d_\lambda(G)\ge 2$.

(ii).
Suppose that $H_i(G)$ is disconnected. 
For each $\lambda\in \O_i(G)$,
$|N_{H_i(G)}(\lambda)|=
d_\lambda(G)-1\ge 1$ by (i).
Thus
$\mathcal O_{i+1}(G)$ contains two elements lying in different components of $H_i(G)$.
Let $(\mu,\mu',A,B)$ be a quadruple maximizing $|A\cap B|$ among all quadruples such that $\mu,\mu'\in\mathcal O_{i+1}(G)$ lie in different components of $H_i(G)$ and 
$A, B$ are edge sets of spanning forests of $G$ inducing $\mu, \mu'$, respectively. Then $A\ne B$ and $|A|=i+1=|B|$. Let $b\in B\setminus A$.

Note that $e_0\notin A\cup B$, and both 
$G\langle A\cup\{e_0\}\rangle$
and $G\langle B\cup\{e_0\}\rangle$ are  forests. 
If $G\langle A\cup\{e_0,b\}\rangle $  is a forest, then let $a$ be any element in $A\setminus B$. 
Otherwise, let $C$ be 
the unique cycle in $G\langle A\cup\{e_0,b\}\rangle$. Since $G\langle B\cup\{e_0\}\rangle$ is a forest, we have $E(C)\cap (A\setminus B)\neq \emptyset$. Let $a\in E(C)\cap (A\setminus B)$ in this case. 


Let $A'=(A\setminus \{a\})\cup \{b\}$. Then $|A'\cap B|=|A\cap B|+1$, and $G\langle A'\cup\{e_0\}\rangle$ is a forest due to the choice of $a$.
Further, let $\pi_1,\pi_2$ be the connected partitions of $V(G)$ induced by $A\setminus\{a\}$ and $A'$, respectively. Then $\pi_1\in \O_{i}(G)$ and $\pi_2\in\O_{i+1}(G)$.
Moreover, $\pi_1\to \pi_2$ and $\pi_1\to \mu$, which implies that $\pi_1\pi_2,\pi_1\mu\in E(H_i(G))$. Thus $\pi_2$ is in a different component from $\mu'$ in $H_i(G)$. However, the quadruple $(\pi_2,\mu',A',B)$ has $|A'\cap B|=|A\cap B|+1$, a contradiction to the choice of $(\mu, \mu', A, B)$. Hence $H_i(G)$ is connected.
\end{proof}

We will also need the following lemma concerning flows on $H_i(G)$.
Recall that $E_G(x)$ is the set of edges incident with $x$ in $G$, and $N_G(x)$ is the set  of vertices adjacent to $x$ in $G$.

\begin{lemma}
	\label{lem:tree-flow}
Let $G$ be a graph with $R(G)\ge 2$ and let $0\le i\le R(G)-2$.
Suppose that $\rho$ is a vertex labelling of $H_i(G)$ with $\sum\limits_{x\in V(H_i(G))}
\rho(x)=0$. 
Then there is a vertex labelling $\phi$ of $H_i(G)$ such that for each $x\in V(H_i(G))$,
\aln{eq3-1}{
\rho(x)=	
\sum_{e=xy\in E_{H_i(G)}(x)}
\left(\phi(x)-\phi(y) \right)
=
\sum_{y\in N_{H_i(G)}(x)}
|\mathcal T_{\lambda}(G)|
\left(\phi(x)-\phi(y) \right),
}
where $\lambda$ is the only element in $\{x,y\}\cap 
\mathcal O_i(G)$. 
\end{lemma}

\begin{proof}
	By the definition of $H_i(G)$, the last two expressions in 
	\eqref{eq3-1} are equal. Thus, it suffices to prove the first equality in \eqref{eq3-1}.

Denote by $\T$ the set of spanning trees of $H_i(G)$,  and $\F$ the set of spanning forests of $H_i(G)$ with exactly two components.  By Lemma~\ref{se4-l1}(ii), $|\T|>0$.

For any $S\subseteq V(H_i(G))$, let
 $\rho(S)=\sum_{s\in S}\rho(s)$. 
For any $x\in V(H_i(G))$ and $F\in\F$, denote by $S_x(F)$ the vertex set of the component of $F$ containing $x$,
and define
\equ{eq3-2}
{
 \phi(x)=\frac{1}{2|\T|}\sum_{F\in\F}\rho(S_x(F)).
}
We shall prove that (\ref{eq3-1}) holds.

For any two vertices $x$ and $y$ in $H_i(G)$
and $F\in \F$, 
if $x$ and $y$ are in the same component of $F$, then $\rho(S_x(F))=\rho(S_y(F))$. Otherwise, $x$ and $y$ are in different components of $F$. Then $\rho(S_x(F))-\rho(S_y(F))
=2\rho(S_x(F))$ 
by the condition $\rho(V(H_i(G)))=0$.
Fix $x\in V(H_i(G))$. 
Then for any $e=xy\in E(H_i(G))$, 
\eqref{eq3-2} gives
\aln{eq4-2}{
2|\T| (\phi(x)-\phi(y))&= \sum_{F\in\F}\left(
\rho(S_x(F))-\rho(S_y(F))\right)\nonumber\\
&=\sum_{F\in\F\atop x,y~\text{in different components of}~F}\left(\rho(S_x(F))-\rho(S_y(F))\right)\nonumber\\
&=\sum_{F\in\F\atop x,y~\text{in different components of}~F}2\rho(S_x(F))\nonumber\\
&=\sum_{T\in\T\atop e=xy\in E(T)}2\rho(S_x(T-e)).}
Thus by (\ref{eq4-2}),
\aln{}{
\sum_{e=xy\in E_{H_i(G)}(x)}|\T|(\phi(x)-\phi(y))
&=\sum_{e=xy\in E_{H_i(G)}(x)}
  \sum_{
  T:\, T\in\T\atop 
  	e=xy\in E(T)
  }
\rho(S_x(T-e))\nonumber\\
&=\sum_{T\in\T}\sum_{e=xy\in E(T)}
\rho(S_x(T-e)).\nonumber
}
Therefore, it suffices to show that 
$\sum\limits_{e=xy\in E(T)}
\rho(S_x(T-e))=\rho(x)$ for each $T\in\T$.

Now fix a spanning tree $T$ of $H_i(G)$. Suppose
$y_1,y_2, \dots, y_d$ are the neighbours of $x$ in $T$.
Since $T$ is a tree, the $d+1$
sets $\{x\}, S_{y_1}(T-xy_1), S_{y_2}(T-xy_2), \dots, S_{y_d}(T-xy_d)$ form a partition of $V(H_i(G))$.
Moreover, since $\rho(V(T))=\rho(V(H_i(G)))=0$, we have 
$$
\rho(x)=
-\sum_{j=1}^d \rho(S_{y_j}(T-xy_j))
=\sum_{j=1}^d \rho(S_{x}(T-xy_j))
=\sum_{e=xy\in E(T)}
\rho(S_x(T-e)).
$$

The proof is complete.
\end{proof}

\section{A key proposition
\label{sec4}}

Recall that to establish Theorem~\ref{thm:main}, it suffices to prove that $ b_i(G)^2>b_{i-1}(G)b_{i+1}(G)$ for all $1\le i\le R(G)-2$.
In this section, 
we further reduce the proof of  
these inequalities 
to~\eqref{eq:rank}.

Let $0\le i\le R(G)-1$ and $\varphi$ be a vertex labelling of $M_i(G)$. Define for each subgraph $K$ of $M_i(G)$ that
\aln{eq:form1}{
\mathcal E_K(\varphi)=\sum_{e=xy\in E(K)}(\varphi(x)-\varphi(y))^2.}
Then
\aln{eq:form2}{
\mathcal E_{M_i(G)}(\varphi)=\sum_{\lambda \in \cP_i(G)\atop \lambda\to\mu}|\T_\lambda(G)|(\varphi(\lambda)-\varphi(\mu))^2.
}
We introduce a result on 
	$\mathcal E_{H_i(G)}(\varphi)$
	which will be applied in the next section.
	
\begin{lemma}
	\label{s5-le1}
	Let $G$ be a graph with $R(G)\ge 2$ and let $0\le i\le R(G)-2$. 
	Suppose that 
	$\rho$ is a vertex labelling of 
	$H_i(G)$ with $\sum\limits_{x\in V(H_i(G))}
	\rho(x)=0$, and  $\phi$ 
	is a vertex labelling 
	of $H_i(G)$ satisfying 
	\eqref{eq3-1} for all 
	$x\in V(H_i(G))$.
		Then
$$
	\mathcal E_{H_i(G)}(\varphi)
	-2\sum_{x\in V(H_{i}(G))}\varphi(x)
	\rho(x)
	=\mathcal E_{H_i(G)}(\varphi-\phi)-\mathcal E_{H_i(G)}(\phi)	.
$$
\end{lemma}

\begin{proof}
By (\ref{eq3-1}), 
\aln{eq6-25}{
	\sum_{x\in V(H_i(G))}\varphi(x)\rho(x)
	&=\sum_{x\in V(H_i(G))}
	\sum_{e=xy\in E_{H_i(G)}(x)}\varphi(x)(\phi(x)-\phi(y))\nonumber\\
	&=\sum_{e=xy\in E(H_i(G))}
	\left(\varphi(x)(\phi(x)-\phi(y))+\varphi(y)(\phi(y)-\phi(x))\right)\nonumber\\
	&=\sum_{e=xy\in E(H_i(G))}\left(\varphi(x)-\varphi(y)\right)\left(\phi(x)-\phi(y)\right).
}
Then (\ref{eq:form1}) and (\ref{eq6-25}) together give
\aln{}{
	&\mathcal E_{H_i(G)}(\varphi)-2\sum_{x\in V(H_{i}(G))}\varphi(x)\rho(x)\nonumber\\
	=&\sum_{e=xy\in E(H_i(G))}\left((\varphi(x)-\varphi(y))^2-2\left(\varphi(x)-\varphi(y)\right)\left(\phi(x)-\phi(y)\right)
	\right)\nonumber\\
	=&\sum_{e=xy\in E(H_i(G))}\left((\varphi(x)-\varphi(y))-(\phi(x)-\phi(y))\right)^2-\sum_{e=xy\in E(H_i(G))}\left(\phi(x)-\phi(y)\right)^2
	\nonumber\\
	=&\sum_{e=xy\in E(H_i(G))}\left((\varphi(x)-\phi(x))-(\varphi(y)-\phi(y))\right)^2-\sum_{e=xy\in E(H_i(G))}\left(\phi(x)-\phi(y)\right)^2
	\nonumber\\
	=&\mathcal E_{H_i(G)}(\varphi-\phi)-\mathcal E_{H_i(G)}(\phi).\nonumber\qedhere
}
\end{proof}

Further, define
\aln{eq:form}{
	Q_{M_i(G)}(\varphi)=\sum_{\pi\in V(M_i(G))}|\T_\pi(G)| \varphi(\pi)^2-\mathcal E_{M_i(G)}(\varphi).
}

Note that $b_{i+1}(G)>0$ by Lemma~\ref{se2-le1}(iii)
 when $-1\le i\le R(G)-2$.
Now we reduce the proof of $b_i(G)^2>b_{i-1}(G)b_{i+1}(G)$ for all $1\le i\le R(G)-2$ to establishing an upper bound of $ Q_{M_i(G)}(\varphi)$ for any $\varphi$.

\begin{lemma}\label{lem9}
Let $G$ be a graph with $R(G)\ge 3$. For each $1\le i\le R(G)-2$, if 
\begin{equation}\label{eq:rank}
 Q_{M_i(G)}(\varphi)\le
 \frac{1}{b_{i+1}(G)}\left(\sum_{\mu\in\cP_{i+1}(G)}|\T_\mu(G)| \varphi(\mu)\right)^2
 \end{equation} 
 holds for all vertex labellings $\varphi$ of $M_i(G)$,
 then $b_i(G)^2>b_{i-1}(G)b_{i+1}(G)$.
\end{lemma}

\begin{proof}
Let $1\le i\le R(G)-2$,
let $\lambda$ be a fixed
element in $\cP_i(G)$
and let  $d=d_\lambda(G)$. Then $|\T_\lambda(G)|>0$. 
Since $G_\lambda$ has $n-i\ge n-R(G)+2=c(G)+2$ components, we have $d=d_\lambda(G)>0$.
 
Let $\varphi_1$ be the vertex labelling of $M_i(G)$
such that $\varphi_1(\lambda)=d+1$ and $\varphi_1(\pi)=d$ for all $\pi\in V(M_i(G))\setminus \{\lambda\}$.
Then by \eqref{eq:form} and Lemma~\ref{lem5}(i), 
\aln{ineq3-3}{
Q_{M_i(G)}(\varphi_1)&=\sum_{\pi\in V(M_i(G))}|\T_\pi (G)|\varphi_1(\pi)^2-\mathcal E_{M_i(G)}(\varphi_1)\nonumber\\
&=  (a_{i+1}(G)+a_i(G))d^2+|\T_\lambda(G)| \left( (d+1)^2-d^2\right )
-d\, |\T_\lambda(G)|\nonumber\\
&= (a_{i+1}(G)+a_i(G))d^2+|\T_\lambda(G)| \left(d+1\right )\nonumber\\
&>d^2(a_{i+1}(G)+a_i(G)).
}   

On the other hand,
Lemma~\ref{lem5}(i) gives
\aln{ineq3-4}
{
\frac{1}{b_{i+1}(G)}\left(\sum_{\mu\in\cP_{i+1}(G)}|\T_\mu(G)| \varphi_1(\mu)\right)^2
= \frac {d^2}{b_{i+1}(G)}
\left(\sum_{\mu\in\cP_{i+1}(G)}
|\T_\mu(G)| \right)^2= \frac {d^2a_{i+1}(G)^2}{b_{i+1}(G)}.
}

Then by \eqref{eq:rank}, (\ref{ineq3-3}) and (\ref{ineq3-4}),
$$
d^2(a_{i+1}(G)+a_i(G))<\frac {d^2a_{i+1}(G)^2}{b_{i+1}(G)}.
$$
Since $d>0$ and $b_{i+1}(G)>0$, we further have
$$
b_{i+1}(G)(a_{i+1}(G)+a_i(G))<
a_{i+1}(G)^2.
$$ 
Thus, it follows from Lemma~\ref{se2-le1}(i) that
\begin{align*}
	0&<a_{i+1}(G)^2-b_{i+1}(G)(a_i(G)+a_{i+1}(G))\\
	&= (b_{i+1}(G)+b_i(G))^2-b_{i+1}(G)(b_{i-1}(G)+2b_i(G)+b_{i+1}(G))\\
	&=b_i(G)^2-b_{i-1}(G)b_{i+1}(G).
	\qedhere
\end{align*}
\end{proof}

Now for each $0\le i\le R(G)-2$ and any vertex labelling $\varphi$ of $M_i(G)$, define
\equ{se4-e1}
{
\Delta_{G,i}(\varphi)= \frac{1}{b_{i+1}(G)}\left(\sum_{\mu\in\cP_{i+1}(G)}|\T_\mu (G)|\varphi(\mu)\right)^2 -  Q_{M_i(G)}(\varphi).
}
Then it remains to prove the key proposition below.

\begin{proposition}\label{lem:rank}
Let $G$ be a graph with $R(G)\ge 2$. For each $0\le i\le R(G)-2$, $\Delta_{G,i}(\varphi)\ge 0$
 holds for all vertex labellings $\varphi$ of $M_i(G)$.
\end{proposition}

\section{Proof of Proposition~\ref{lem:rank}}\label{sec5}

In this section, we prove Proposition~\ref{lem:rank} by induction on $i$.
We shall establish the initial case in Section~\ref{subsec6-1}, derive another expression for $\Delta_{G,i}(\varphi)$ in Section~\ref{subsec6-2}, apply the induction hypothesis to $G_\mu$ for all $\mu\in\O_{i+1}(G)$
in Section~\ref{subsec6-3}, and complete the proof by establishing an inequality in Section~\ref{subsec6-4}.


\subsection{Initial step
\label{subsec6-1}}

In this subsection, we deal with the case $i=0$ for Proposition~\ref{lem:rank}.

Let $G$ be a graph with $R(G)\ge 2$ and $m=|E(G)|$. Then $m\ge R(G)\ge 2$. Moreover, $\nbrokene_1(G)=\{\{e\}: e\in E(G)\setminus\{e_0\}\}$, implying that $b_1(G)=m-1$.

Now we consider the merger graph $M_0(G)$.
It is clear that $\cP_0(G)$ consists of only one element, denoted by $\lambda_0$, where each component of $G_{\lambda_0}$ is a single vertex in $G$. Thus $\T_{\lambda_0}(G)=\{\emptyset\}$.
On the other hand, each member $\mu$ of $\mathcal P_1(G)$ is the component partition of a spanning forest of $G$ with one edge. Then $\T_\mu(G)=\{E(G_\mu)\}$ and $|\mathcal P_1(G)|=m$. Since every $\mu\in \cP_1(G)$ is a successor of $\lambda_0$, $M_0(G)$ is a simple star.

Let $\varphi$ be an arbitrary vertex labelling of $M_0(G)$, where $s=\varphi(\lambda_0)$ and $D=\sum_{\mu\in\mathcal P_1(G)}\varphi(\mu)$.
By \eqref{eq:form2} and \eqref{eq:form},
\aln{eq5-6}{
 Q_{M_0(G)}(\varphi)=s^2+\sum_{\mu\in\cP_1(G)}\varphi(\mu)^2
              -\sum_{\mu\in\cP_1(G)}(s-\varphi(\mu))^2
           =2sD-(m-1)s^2 .
}
Then by (\ref{se4-e1}) and (\ref{eq5-6}),
$$
 \Delta_{G,0}(\varphi)
=\frac{D^2}{m-1}-2sD+(m-1)s^2
 =\frac{(D-(m-1)s)^2}{m-1}\ge0 .
$$

Hence Proposition~\ref{lem:rank} is proven when $i=0$.

\subsection{Another expression for $\Delta_{G,k}(\varphi)$
\label{subsec6-2}}

In what follows, 
we assume that 
$\Delta_{G',k-1}(\psi)\ge 0$
for all graphs $G'$ with $R(G')\ge 2$, where 
$0\le k-1\le R(G')-2$ 
and $\psi$ is an arbitrary vertex labelling of $M_{k-1}(G')$.

Now let $G$ be a graph with $R(G)\ge 2$ and $k\le R(G)-2$, and let $\varphi$ be 
any vertex labelling of $M_k(G)$.
To prove that $\Delta_{G,k}(\varphi)\ge 0$, we shall derive an alternative expression for $\Delta_{G,k}(\varphi)$ 
in Lemma~\ref{lem11}.

We first define another vertex labelling $\rho$ of $H_k(G)$ by
\aln{eq:flow-loads}{
 \rho(x)=
				 \begin{cases}
				 |\T_x(G)| \varphi(x^+),&\forall x\in\mathcal O_k(G),\\
				 |\T_x(G)|(\varphi(x)-t),&\forall x\in\mathcal O_{k+1}(G),
				 \end{cases}
\qquad
t=\frac{\sum_{\mu\in\cP_{k+1}(G)}|\T_\mu(G)| \varphi(\mu)}{b_{k+1}(G)}.
}
We shall show 
$\sum\limits_{x\in V(H_k(G))}
\rho(x)=0$ for applying Lemma~\ref{lem:tree-flow}.

\begin{lemma}
	\label{s4-2-new-l1}
	For the vertex labelling $\rho$ of $H_k(G)$ given in \eqref{eq:flow-loads},
	$
	\sum\limits_{x\in V(H_k(G))}
	\rho(x)=0.
	$
\end{lemma}

\begin{proof}
		By Lemma~\ref{lem6}(ii),
\aln{eq6-4}{
		 \sum_{\lambda\in\mathcal O_k(G)}|\T_\lambda(G)| \varphi(\lambda^+)
		 =\sum_{\mu\in\mathcal C_{k+1}(G)}
		     \sum_{
		     \lambda\in \mathcal O_k(G)\atop 
		     	\lambda^+=\mu
		     }
		       |\T_\lambda(G)| \varphi(\mu)
		       =\sum_{\mu\in\mathcal C_{k+1}(G)}\varphi(\mu)|\T_\mu(G)|.
}
Then Lemma~\ref{lem6}(i),
the definition of $t$ in
\eqref{eq:flow-loads} and (\ref{eq6-4}) together give
\begin{align*}
		 \sum_{x\in V(H_k(G))}\rho(x)
		 &=\sum_{\lambda\in\mathcal O_k(G)}	 |\T_\lambda(G)| \varphi(\lambda^+)
		   +\sum_{\mu\in\mathcal O_{k+1}(G)}|\T_\mu(G)|(\varphi(\mu)-t)\nonumber\\
		 &=\sum_{\mu\in\mathcal C_{k+1}(G)}\varphi(\mu)|\T_\mu(G)|  +\sum_{\mu\in\mathcal O_{k+1}(G)}|\T_\mu(G)|(\varphi(\mu)-t)\nonumber\\
		 &=\sum_{\mu\in\cP_{k+1}(G)}\varphi(\mu)|\T_\mu(G)| -t\sum_{\mu\in\mathcal O_{k+1}(G)}|\T_\mu(G)|\nonumber\\
		 &=\sum_{\mu\in\cP_{k+1}(G)}\varphi(\mu)|\T_\mu(G)| -tb_{k+1}(G)
		 \nonumber\\
		 &=0.\qedhere
\end{align*}
\end{proof}

By Lemmas~\ref{s4-2-new-l1} 
	and~\ref{lem:tree-flow}, 
	there is a vertex labelling $\phi$ of $H_k(G)$ such that (\ref{eq3-1}) holds for all $x\in V(H_k(G))$.
Moreover, define
\aln{se4-3-e1}
{
\Psi_k=\sum_{\mu\in\mathcal O_{k+1}(G)}|\T_\mu(G)|(\varphi(\mu)-t)^2,
} 
and define for each $\lambda\in\mathcal C_k(G)$ that
\aln{se4-3-e2}
{
Z(\lambda)=
\sum_{
\mu\in N_{M_k(G)}(\lambda)
}
(\varphi(\mu)-\varphi(\lambda))^2-\varphi(\lambda)^2.
}
We now establish another expression for  $	\Delta_{G,k}(\varphi)$.

\begin{lemma}\label{lem11}
	For the vertex labelling $\rho$ of $H_k(G)$ given in \eqref{eq:flow-loads} and the vertex labelling $\phi$ of $H_k(G)$ 
satisfying  (\ref{eq3-1}) 
for all $x\in V(H_k(G))$,
$$
	\Delta_{G,k}(\varphi)
	=\mathcal E_{H_k(G)}(\varphi-\phi)-\mathcal E_{H_k(G)}(\phi)+\Psi_k+\sum_{\lambda\in\mathcal C_k(G)}|\T_\lambda(G)| Z(\lambda).
$$
\end{lemma}

\begin{proof}
By (\ref{se4-e1}), \eqref{eq:form} and 
the definition of $t$ in
\eqref{eq:flow-loads},
we have
\aln{eq6-14}{
\Delta_{G,k}(\varphi)
&=\frac{1}{b_{k+1}(G)}
  \left(\sum_{\mu\in\mathcal P_{k+1}(G)}
  |\T_\mu(G)| \varphi(\mu)\right)^2-Q_{M_k(G)}(\varphi)\nonumber\\
&=b_{k+1}(G) t^2
  -\sum_{\lambda\in\mathcal P_k(G)}|\T_\lambda(G)| \varphi(\lambda)^2
  -\sum_{\mu\in\mathcal P_{k+1}(G)}|\T_\mu(G)| \varphi(\mu)^2+\mathcal E_{M_k(G)}(\varphi).
}

Lemma~\ref{lem6}(i) clearly gives
\aln{eq6-16}
{b_{k+1}(G)t^2
=	\sum_{\mu\in\mathcal O_{k+1}(G)}|\T_\mu(G)|\,
t^2.
}

Also, it is trivial that
\aln{eq6-18}{
\sum_{\lambda\in\mathcal P_k(G)}|\T_\lambda(G)| \varphi(\lambda)^2=\sum_{\lambda\in\mathcal O_k(G)}|\T_\lambda(G)| \varphi(\lambda)^2+\sum_{\lambda\in\mathcal C_k(G)}|\T_\lambda(G)| \varphi(\lambda)^2,}
and 
\aln{eq6-19}{
\sum_{\mu\in\mathcal P_{k+1}(G)}|\T_\mu(G)| \varphi(\mu)^2=\sum_{\mu\in\mathcal O_{k+1}(G)}|\T_\mu(G)| \varphi(\mu)^2+\sum_{\mu\in\mathcal C_{k+1}(G)}|\T_\mu(G)| \varphi(\mu)^2,
}
where the second summation on the right-hand side in \eqref{eq6-19}
can be rewritten as a sum over $\lambda\in \mathcal O_k(G)$
by applying Lemma~\ref{lem6}(ii):
\aln{eq6-17}{
 \sum_{\mu\in\mathcal C_{k+1}(G)}|\T_\mu(G)| \varphi(\mu)^2
 =\sum_{\mu\in\mathcal C_{k+1}(G)}
\sum_{\lambda\in \mathcal O_k(G)  	
\atop    	\lambda^+=\mu
}
  |\T_\lambda(G)| \varphi(\mu)^2
 =\sum_{\lambda\in\mathcal O_k(G)}|\T_\lambda(G)| \varphi(\lambda^+)^2.
}

Moreover, note that every successor of a closed $\lambda\in \cP_k(G)$ is closed, whereas
an open $\lambda\in\cP_k(G)$ has exactly one closed successor
$\lambda^+$.
Then, by (\ref{eq:form2}), 
\aln{eq6-15}{
 \mathcal E_{M_k(G)}(\varphi)
 =& \sum_{\lambda \in \O_k(G)\atop \lambda\to\mu}|\T_\lambda(G)|(\varphi(\lambda)-\varphi(\mu))^2
 + \sum_{\lambda \in \C_k(G)\atop \lambda\to\mu}|\T_\lambda(G)|(\varphi(\lambda)-\varphi(\mu))^2
 \nonumber\\
=& \sum_{\substack{\lambda \in \O_k(G)\\\mu\in\O_{k+1}(G)\\ \lambda\to\mu}}|\T_\lambda(G)|(\varphi(\lambda)-\varphi(\mu))^2+\sum_{\substack{\lambda \in \O_k(G)\\\mu\in\C_{k+1}(G)\\ \lambda\to\mu}}|\T_\lambda(G)|(\varphi(\lambda)-\varphi(\mu))^2\nonumber\\
&+\sum_{
	\lambda \in \C_k(G)\atop 
\mu\in N_{M_k(G)}(\lambda)
}
|\T_\lambda(G)|(\varphi(\lambda)-\varphi(\mu))^2\nonumber\\ 
 =&\mathcal E_{H_k(G)}(\varphi)
  +\sum_{\lambda\in\mathcal O_k(G)}|\T_\lambda(G)|(\varphi(\lambda)-\varphi(\lambda^+))^2
  \nonumber \\
 & +\sum_{\lambda\in\mathcal C_k(G)}
  |\T_\lambda(G)|
   \sum_{
   \mu\in N_{M_k(G)}(\lambda)
}
 (\varphi(\mu)-\varphi(\lambda))^2.     
}

Then (\ref{eq6-14})--(\ref{eq6-15}) and (\ref{se4-3-e2}) together yield
\aln{6-20}{
\Delta_{G,k}(\varphi)
=&\sum_{\mu\in\mathcal O_{k+1}(G)}|\T_\mu(G)| t^2
-\sum_{\lambda\in\mathcal O_k(G)}|\T_\lambda(G)| \varphi(\lambda)^2-\sum_{\lambda\in\mathcal C_k(G)}|\T_\lambda(G)| \varphi(\lambda)^2\nonumber\\
&-\sum_{\mu\in\mathcal O_{k+1}(G)}|\T_\mu(G)| \varphi(\mu)^2-\sum_{\lambda\in\mathcal O_k(G)}|\T_\lambda(G)| \varphi(\lambda^+)^2+\mathcal E_{H_k(G)}(\varphi)\nonumber\\
 & +\sum_{\lambda\in\mathcal O_k(G)}|\T_\lambda(G)|(\varphi(\lambda)-\varphi(\lambda^+))^2
  +\sum_{\lambda\in\mathcal C_k(G)}|\T_\lambda(G)|
 \sum_{
 \mu\in N_{M_k(G)}(\lambda)
}
 (\varphi(\mu)-\varphi(\lambda))^2
       \nonumber\\
=&\mathcal E_{H_k(G)}(\varphi)
+\sum_{\lambda\in\mathcal C_k(G)}
|\T_\lambda(G)|
  \left(\sum_{
  		\mu\in N_{M_k(G)}(\lambda)
  }
  (\varphi(\mu)-\varphi(\lambda))^2
  -\varphi(\lambda)^2\right)
  \nonumber\\
&+\sum_{\lambda\in\mathcal O_k(G)}|\T_\lambda(G)|
  \left((\varphi(\lambda)-\varphi(\lambda^+))^2
  -\varphi(\lambda)^2-\varphi(\lambda^+)^2\right)\nonumber\\
&+\sum_{\mu\in\mathcal O_{k+1}(G)}
  |\T_\mu(G)|(t^2-\varphi(\mu)^2)\nonumber\\
  =&\mathcal E_{H_k(G)}(\varphi)+\sum_{\lambda\in\mathcal C_k(G)}|\T_\lambda(G)|Z(\lambda)-2\sum_{\lambda\in\mathcal O_k(G)}|\T_\lambda(G)|\varphi(\lambda)\varphi(\lambda^+)\nonumber\\
 & +\sum_{
 \mu\in\mathcal O_{k+1}(G)
 }
    |\T_\mu(G)|(t^2-\varphi(\mu)^2).
}

By (\ref{eq:flow-loads}), for each $\lambda\in\O_k(G)$ we have that
\aln{6-21}{
|\T_\lambda(G)|\varphi(\lambda)\varphi(\lambda^+)=\varphi(\lambda)\rho(\lambda).}
Similarly, for each $\mu\in\O_{k+1}(G)$,
\aln{6-22}{
 |\T_\mu(G)|(t^2-\varphi(\mu)^2)
 &= |\T_\mu(G)|\bigl((\varphi(\mu)-t)^2-2\varphi(\mu)(\varphi(\mu)-t)\bigr)\nonumber\\
 &
 = |\T_\mu(G)|(\varphi(\mu)-t)^2-2\varphi(\mu)\rho(\mu).
}
Then by (\ref{6-20})--(\ref{6-22}) and (\ref{se4-3-e1}),
\aln{}{
\Delta_{G,k}(\varphi)=&\mathcal E_{H_k(G)}(\varphi)+\sum_{\lambda\in\mathcal C_k(G)}|\T_\lambda(G)|Z(\lambda)
-2\sum_{\lambda\in\mathcal O_k(G)}\varphi(\lambda)\rho(\lambda)\nonumber\\
&+\sum_{\mu\in\mathcal O_{k+1}(G)} |\T_\mu(G)|(\varphi(\mu)-t)^2-\sum_{\mu\in\mathcal O_{k+1}(G)}
2\varphi(\mu)\rho(\mu)\nonumber\\
=&\mathcal E_{H_k(G)}(\varphi)+\sum_{\lambda\in\mathcal C_k(G)}|\T_\lambda(G)|Z(\lambda)-2\sum_{\lambda\in V(H_{k}(G))}\varphi(\lambda)\rho(\lambda)+\Psi_k
\nonumber\\
=&\mathcal E_{H_k(G)}(\varphi-\phi)-\mathcal E_{H_k(G)}(\phi)+\Psi_k+\sum_{\lambda\in\mathcal C_k(G)}|\T_\lambda(G)| Z(\lambda),
\nonumber
}
where the last expression follows from
Lemma~\ref{s5-le1}.
\end{proof}

\subsection{Applying the induction hypothesis
\label{subsec6-3}}

Recall that $k\ge 1$.
Let $\mu\in\mathcal O_{k+1}(G)$. Then
$R(G_\mu)=k+1\ge 2$.
Moreover, since $k-1=R(G_\mu)-2$,
the induction hypothesis implies that
$\Delta_{G_\mu,k-1}(\psi)\ge 0$ for any vertex labelling $\psi$ of $M_{k-1}(G_\mu)$. 
We shall combine this with Lemma~\ref{lem11} to complete
the induction in the final two subsections.

We first consider the graph $M_{k-1}(G_\mu)$.
Note that $V(M_{k-1}(G_\mu))=\cP_{k-1}(G_\mu)\cup \cP_{k}(G_\mu)$, where $\cP_{k-1}(G_\mu), \cP_{k}(G_\mu)\neq\emptyset$ as $k\ge 1$.
Since $\mu\in\mathcal O_{k+1}(G)$, each element in $V(M_{k-1}(G_\mu))$ is also open in $G$. 
Then it is clear that $
\cP_{k-1}(G_\mu)=\{\kappa\in \O_{k-1}(G):\kappa\le \mu\}$ 
and 
$
\cP_{k}(G_\mu)
=\{\lambda\in
\O_{k}(G):\lambda\to\mu\}
=N_{H_k(G)}(\mu). 
$
Moreover, for each $\pi\le\mu$, we have $|\T_\pi(G_\mu)|=|\T_\pi(G)|$ as $(G_\mu)_\pi= G_\pi$.

It is known that 
 $\phi$ is a vertex labelling of $H_k(G)$  satisfying  
(\ref{eq3-1}) 
for all $x\in V(H_k(G))$.
Now we extend $\phi$  to $\mathcal O_{k-1}(G)$.
For any $\kappa\in\mathcal O_{k-1}(G)$,  $d_\kappa(G)\ge2$ follows from Lemma~\ref{se4-l1}(i). 
Define for each  $\kappa\in\mathcal O_{k-1}(G)$ that
\aln{eq6-31}{
		 \phi(\kappa)=
		 \frac{1}{d_\kappa(G)-1}
		 \left(
		 \varphi(\kappa^+)+
		 \sum_{
		 \lambda\in N_{H_{k-1}(G)}(\kappa)
	 }
	 \phi(\lambda)
		 \right).
}
		Since $\kappa$ has exactly $d_\kappa(G)-1$ open successors, (\ref{eq6-31}) gives
		\begin{equation}
	\label{eq:flow-extend}
		 \sum_{
		 		\lambda\in N_{H_{k-1}(G)}(\kappa)
		 }
		 (\phi(\kappa)-\phi(\lambda))
		 =(d_\kappa(G)-1)\phi(\kappa)
		 -\sum_{
		 		\lambda\in N_{H_{k-1}(G)}(\kappa)
		 }
		 \phi(\lambda)
		 =\varphi(\kappa^+).
		\end{equation}
	
Let $\omega_\mu$ be 
a vertex labelling 
of $M_{k-1}(G_\mu)$ such that $\omega_\mu(\pi)=\phi(\pi)-\phi(\mu)$ for each $\pi\in V(M_{k-1}(G_\mu))$.
Then $\Delta_{G_\mu,k-1}(\omega_\mu)\ge 0$ follows from the induction hypothesis.

For each $\kappa\in\mathcal O_{k-1}(G)$, let
\aln{eq:flow-B}{
	\beta(\kappa)=
	\sum_{
\lambda\in N_{H_{k-1}(G)}(\kappa)}
	(d_\lambda(G)-1)\left(\phi(\lambda)-\phi(\kappa)\right)^2
	-\sum_{\pi\in\mathcal O_{k+1}(G)
			\atop 
			\pi:\, \kappa\le\pi
		}
	\left(\phi(\pi)-\phi(\kappa)\right)^2.
}
Note that $\beta(\kappa)$ is independent of the choice of $\mu$.

The following lemma relates $\Delta_{G,k}(\varphi)$ to $	\sum\limits_{\mu\in\mathcal O_{k+1}(G)}
	\Delta_{G_\mu,k-1}(\omega_\mu)$.

\begin{lemma}\label{lem12}
	The following results hold:
\aln{eq666}{
	\sum\limits_{\mu\in\mathcal O_{k+1}(G)}
	\Delta_{G_\mu,k-1}(\omega_\mu)
	=\Psi_k-\E_{H_k(G)}(\phi)
	+\sum\limits_{\kappa\in\mathcal O_{k-1}(G)}
	|\mathcal T_\kappa(G)|\beta(\kappa),
}
and 
\aln{eq667}
{
\Delta_{G,k}(\varphi)
=\mathcal E_{H_k(G)}(\varphi-\phi)
+\sum\limits_{\mu\in\mathcal O_{k+1}(G)}
\Delta_{G_\mu,k-1}(\omega_\mu)+\sum\limits_{\kappa\in\mathcal O_{k-1}(G)}
|\T_\kappa(G)|\left(Z(\kappa^+)-\beta(\kappa)\right).
}
\end{lemma}

\begin{proof}
For any 
$\mu\in\O_{k+1}(G)$, (\ref{se4-e1}) and (\ref{eq:form}) together yield
\aln{eq6-6-24}{
\Delta_{G_\mu,k-1}(\omega_\mu)
&=\frac{1}{b_k(G_\mu)}\left(\sum_{\lambda\in\cP_{k}(G_\mu)}|\T_\lambda(G_\mu)|\omega_\mu(\lambda)\right)^2 -  Q_{M_{k-1}(G_\mu)}(\omega_\mu)\nonumber\\
&=\frac{1}{b_k(G_\mu)}
\left(\sum_{
\lambda\in N_{H_k(G)}(\mu)
}
|\T_\lambda(G)|\omega_\mu(\lambda)\right)^2
-\sum_{
\kappa \in \O_{k-1}(G)
\atop
\kappa \le \mu
} |\T_\kappa(G)| \omega_\mu(\kappa)^2
\nonumber\\
&~~~~-\sum_{
	\lambda\in N_{H_k(G)}(\mu)
} |\T_\lambda(G)| \omega_\mu(\lambda)^2
+\mathcal E_{M_{k-1}(G_\mu)}
(\omega_\mu).
}

By \eqref{eq3-1}
and \eqref{eq:flow-loads},
$$
	\sum_{
		\lambda\in N_{H_k(G)}(\mu)
	}
	|
	\T_\lambda(G)|(\phi(\mu)-\phi(\lambda))
	=\rho(\mu)=|\T_\mu(G)|(\varphi(\mu)-t),
$$
implying that 
$$
\sum_{
\lambda\in N_{H_k(G)}(\mu)
}
|\T_\lambda(G)|\omega_\mu(\lambda)=\sum_{
\lambda\in N_{H_k(G)}(\mu)
}
|\T_\lambda(G)|(\phi(\lambda)-\phi(\mu))
   =-|\T_\mu(G)|(\varphi(\mu)-t).
$$
Moreover, Lemma~\ref{lem5}(ii) gives $b_k(G_\mu)=|\T_\mu(G)|>0$. Thus, 
it follows that
\aln{eq6-6-25}{
 \frac{1}{b_k(G_\mu)}
 \left(
\sum_{
	\lambda\in N_{H_k(G)}(\mu)
}
 |\T_\lambda(G)|\omega_\mu(\lambda)\right)^2
 =\frac{\left(-|\T_\mu(G)|(\varphi(\mu)-t)\right)^2}{|\T_\mu(G)|}=|\T_\mu(G)|(\varphi(\mu)-t)^2.
}

Note that for each $\kappa\in \cP_{k-1}(G_\mu)$, $\lambda\in\cP_k(G_\mu)$ is a neighbour of $\kappa$ in $M_{k-1}(G_\mu)$ if and only if  $\kappa \to \lambda\to\mu$. Also, in this case, there are $|\T_\kappa(G)|$ edges between $\kappa$ and $\lambda$.
Thus
\aln{eq6-6-26}{
 \mathcal E_{M_{k-1}(G_\mu)}(\omega_\mu)
 &=\sum_{e=xy\in E(M_{k-1}(G_\mu))}\left(\omega_\mu(x)-\omega_\mu(y)\right)^2\nonumber\\
 &=\sum_{
  	\kappa\in\O_{k-1}(G)
  \atop 
 \kappa\le\mu
}
 |\T_\kappa(G)
 |\sum_{
\lambda:\, \kappa\to\lambda\to\mu
 }
     \bigl(\phi(\lambda)-\phi(\kappa)\bigr)^2.
}

Summing over all $\mu\in O_{k+1}(G)$ in (\ref{eq6-6-24}), we obtain from (\ref{eq6-6-25}),  (\ref{eq6-6-26}) and (\ref{se4-3-e1}) that
\aln{eq10-1}{
& \sum_{\mu\in\mathcal O_{k+1}(G)}\Delta_{G_\mu,k-1}(\omega_\mu)\nonumber\\
=&\sum_{\mu\in\mathcal O_{k+1}(G)}|\T_\mu(G)|(\varphi(\mu)-t)^2
 -\sum_{\mu\in\mathcal O_{k+1}(G)}
    \sum_{
    	\kappa:\, 
    \kappa\in\mathcal O_{k-1}(G)
    \atop
    \kappa\le\mu
    }
    |\T_\kappa(G)|(\phi(\mu)-\phi(\kappa))^2\nonumber\\
&    -\sum_{\mu\in\mathcal O_{k+1}(G)}\sum_{\lambda\to\mu}
    |\T_\lambda(G)|(\phi(\lambda)-\phi(\mu))^2
    +\sum_{\mu\in\mathcal O_{k+1}(G)}
    \sum_{
 	\kappa:\, 
   \kappa\in\mathcal O_{k-1}(G)
   \atop
  \kappa\le\mu
    }
    |\T_\kappa(G)|\sum_{\lambda:\kappa\to\lambda\to\mu}(\phi(\lambda)-\phi(\kappa))^2\nonumber\\
    =&\Psi_k-\sum_{\kappa\in\mathcal O_{k-1}(G)}|\T_\kappa(G)|
      \sum_{\mu:\,   \mu\in\mathcal O_{k+1}(G)
   	\atop \kappa\le\mu
      }
      (\phi(\mu)-\phi(\kappa))^2-\sum_{\mu\in\mathcal O_{k+1}(G)}\sum_{\lambda\to\mu}
          |\T_\lambda(G)|(\phi(\lambda)-\phi(\mu))^2\nonumber\\
                & +\sum_{\kappa\in\mathcal O_{k-1}(G)}|\T_\kappa(G)|
            \sum_{
\lambda:\,
             \lambda\in\mathcal O_k(G)
            	 \atop
           \kappa\to\lambda
            }
            \sum_{
 \mu:\,   \mu\in\mathcal O_{k+1}(G)
            \atop \lambda\to\mu
        }
               (\phi(\lambda)-\phi(\kappa))^2,
}
where
\aln{eq10-2}{
\sum_{\mu\in\mathcal O_{k+1}(G)}\sum_{\lambda\to\mu}
    |\T_\lambda(G)|(\phi(\lambda)-\phi(\mu))^2
 =\sum_{e=xy\in E(H_k(G))}(\phi(x)-\phi(y))^2=\mathcal E_{H_k(G)}(\phi)
}
follows from (\ref{eq:form1}), and
\aln{eq10-3}{
&\sum_{\kappa\in\mathcal O_{k-1}(G)}|\T_\kappa(G)|
          \sum_{
 \lambda:\,
       		\lambda\in\mathcal O_k(G)
       		\atop
       		\kappa\to\lambda
       	}
       \sum_{
\mu:\,   \mu\in\mathcal O_{k+1}(G)
       		\atop \lambda\to\mu
       }
      (\phi(\lambda)-\phi(\kappa))^2\nonumber\\
 ={}&\sum_{\kappa\in\mathcal O_{k-1}(G)}|\T_\kappa(G)|
    \sum_{
\lambda:\,
 		\lambda\in\mathcal O_k(G)
 		\atop
 		\kappa\to\lambda
 }
     (\phi(\lambda)-\phi(\kappa))^2
 \sum_{
 \mu:\,   \mu\in\mathcal O_{k+1}(G)
 		\atop \lambda\to\mu
 }
             1\nonumber\\
 ={}&\sum_{\kappa\in\mathcal O_{k-1}(G)}|\T_\kappa(G)|
             \sum_{
             \lambda\in N_{H_{k-1}(G)}(\kappa)
             }
    (d_\lambda(G)-1)(\phi(\lambda)-\phi(\kappa))^2.
}

Therefore, (\ref{eq10-1})--(\ref{eq10-3}) and (\ref{eq:flow-B}) together
give  
\eqref{eq666}.

Now we prove \eqref{eq667}.
By Lemma~\ref{lem6}(ii),
\aln{eq10-4}{
\sum_{\lambda\in\mathcal C_k(G)}|\T_\lambda(G)| Z(\lambda)
&=\sum_{\lambda\in\mathcal C_k(G)} \left(
\sum_{
	\kappa\in\mathcal O_{k-1}(G)
	\atop
	\kappa^+=\lambda
}
|\T_\kappa(G)|\right)
Z(\lambda)\nonumber\\
&=\sum_{\lambda\in\mathcal C_k(G)} \sum_{
	\kappa\in\mathcal O_{k-1}(G)
	\atop
	\kappa^+=\lambda
}
|\T_\kappa(G)|
Z(\kappa^+)
\nonumber\\ &
=\sum_{\kappa\in\mathcal O_{k-1}(G)}
|\T_\kappa(G)| Z(\kappa^+).
}
Then \eqref{eq667} follows from
 Lemma~\ref{lem11}, \eqref{eq666} and
(\ref{eq10-4}).
\end{proof}

In the expression for $\Delta_{G,k}(\varphi)$ given in \eqref{eq667}, the first term is nonnegative by (\ref{eq:form1}), and the second term is nonnegative by the induction hypothesis. 
Note that $|\T_\kappa(G)|>0$ for each $\kappa\in \O_{k-1}(G)$. Thus, to complete the proof of  Proposition~\ref{lem:rank}, it remains to show $
\beta(\kappa)\leq Z(\kappa^+)$ for each $\kappa\in \O_{k-1}(G)$. This inequality will be established in Lemma~\ref{se4-5-l2} of the final subsection.

\subsection{Final proof
\label{subsec6-4}}

In this subsection, 
we shall prove that $
\beta(\kappa)\leq Z(\kappa^+)$ for each $\kappa\in \O_{k-1}(G)$.

Let $\kappa$ 
be a fixed element in 
$\mathcal O_{k-1}(G)$. 
Define $J$ to 
be  the simple bipartite graph
 with vertex set $L\cup U$, where
$ L=\{\lambda\in\mathcal O_k(G):\kappa\to\lambda\},
 U=\{\pi\in\cP_{k+1}(G):\kappa\le\pi\},$
and $\lambda\pi\in E(J)$ if and only if $\lambda\to\pi$. For each $x\in V(J)$, write $N_J(x)$ as $N(x)$ for short.
Then it is clear that $|N(\lambda)|=d_\lambda(G)$ for each $\lambda\in L$, where $N(\lambda)$ consists of $d_\lambda(G)-1$ open successors and one closed successor of $\lambda$. Moreover, the following lemma reveals the structure of $J$.

\begin{lemma}
	\label{se4-5-l0}
	For any distinct $\lambda,\lambda'\in L$, $|N(\lambda)\cap N(\lambda')|=1$. 
\end{lemma}

\begin{proof}
Since \(\lambda\) and \(\lambda'\) are distinct successors of \(\kappa\), $\lambda$ and $\lambda'$ correspond to two distinct edges $e$ and $f$ of the quotient graph $D_\kappa(G)$, respectively.
Let $\pi$ be the connected partition of $V(G)$ induced by contracting both $e$ and $f$ in $D_\kappa(G)$. Then \(\pi\) has exactly two fewer parts than \(\kappa\), and \(\pi\) is a common successor of \(\lambda\) and \(\lambda'\). Moreover, every common successor of \(\lambda\) and \(\lambda'\) must be coarser than or equal to \(\pi\) and have the same number of parts as \(\pi\). Thus the common neighbour of \(\lambda\) and \(\lambda'\) in $J$ is unique, which implies that $|N(\lambda)\cap N(\lambda')|=1$.
\end{proof}

For any $\lambda\in L$, let $\alpha(\lambda)=\phi(\lambda)-\phi(\kappa)$. Then by \eqref{eq:flow-extend},
\aln{eq6-31-1}
{
 \sum_{\lambda\in L}\alpha(\lambda)
 =\sum_{\lambda\in L}(\phi(\lambda)-\phi(\kappa))
 =-\sum_{
	 	\lambda:\, 
 \lambda\in\mathcal O_k(G)
 \atop
  \kappa\to\lambda
 }
       (\phi(\kappa)-\phi(\lambda))=-\varphi(\kappa^+).
}

For any $\pi\in U$, let
\aln{eq6-32}{
 S(\pi)=\sum_{\lambda \in N(\pi)}\alpha(\lambda),
 \qquad
 Y(\pi)=
 \begin{cases}
    \phi(\pi)-\phi(\kappa),
    &\pi\in \O_{k+1}(G),\\
    \varphi(\pi)-\varphi(\kappa^+),
    &\pi\in \C_{k+1}(G).
 \end{cases}
}
Relations between $S(\pi)$ and $Y(\pi)$ are
established in the following two lemmas.

\begin{lemma}
		\label{se4-5-l1}
For each $\lambda\in L$,
\begin{equation}
	\label{eq:flow-neighbours}
 \sum_{\pi \in N(\lambda)}S(\pi)
     =(d_\lambda(G)-1)\alpha(\lambda)-\varphi(\kappa^+)
     =\sum_{\pi \in N(\lambda)}Y(\pi).
\end{equation}
\end{lemma}

\begin{proof}
Let $\lambda$ be a fixed 
element in $L$.
Then
$$\sum_{\pi \in N(\lambda)}S(\pi)
=\sum_{\pi \in N(\lambda)}\sum_{\lambda'\in N(\pi)}\alpha(\lambda')
= \sum_{\lambda'\in L}\sum_{\pi\in N(\lambda)\cap N(\lambda')}\alpha(\lambda')
=\sum_{\lambda'\in L}
       |N(\lambda)\cap N(\lambda')|\,\alpha(\lambda'),
$$
where by Lemma~\ref{se4-5-l0},
\[
 |N(\lambda)\cap N(\lambda')|=
 \begin{cases}
 d_\lambda(G),&\text{if}~\lambda'=\lambda,\\
 1,&\text{if}~\lambda'\ne\lambda.
 \end{cases}
\]
Consequently,
\aln{eq6-37}{
\sum_{\pi \in N(\lambda)}S(\pi)
=d_\lambda(G) \alpha(\lambda)+
       \sum_{\lambda'\in L\setminus\{\lambda\}}\alpha(\lambda')
 =(d_\lambda(G)-1)\alpha(\lambda)-\varphi(\kappa^+),
}
where the last equality follows from (\ref{eq6-31-1}).

Note that $|\T_\lambda(G)|>0$. Then
by \eqref{eq3-1} and \eqref{eq:flow-loads},
\aln{eq6-7-1}
{
	\sum_{
		\mu\in N_{H_k(G)}(\lambda)
	}
	(\phi(\lambda)-\phi(\mu))
	=\frac{\rho(\lambda)}{|\T_\lambda(G)|}
	=
	\varphi(\lambda^+).
}
Moreover, (\ref{eq6-32}) and (\ref{eq6-7-1}) together yield
\aln{eq6-36}{
 \sum_{\pi\in N(\lambda)}Y(\pi)
 &= Y(\lambda^+)+\sum_{\pi\in N(\lambda)\atop\pi\in \O_{k+1}(G)}Y(\pi)\nonumber\\
 &=\varphi(\lambda^+)-\varphi(\kappa^+)
 +\sum_{
\pi\in N_{H_k(G)}(\lambda)
 }
 (\phi(\pi)-\phi(\kappa))\nonumber\\
 &=\varphi(\lambda^+)-\varphi(\kappa^+)
 + \sum_{
 \pi\in N_{H_k(G)}(\lambda)}
 \left((\phi(\lambda)-\phi(\kappa))-(\phi(\lambda)-\phi(\pi))\right)\nonumber\\
 &= \varphi(\lambda^+)-\varphi(\kappa^+)+(d_\lambda(G)-1)(\phi(\lambda)-\phi(\kappa))
   -\sum_{
\pi\in N_{H_k(G)}(\lambda)	
   }
           (\phi(\lambda)-\phi(\pi))
           \nonumber\\
           &=(d_\lambda(G)-1)\alpha(\lambda)-\varphi(\kappa^+).
}
Then \eqref{eq:flow-neighbours} follows from (\ref{eq6-37}) and (\ref{eq6-36}).
\end{proof}

\begin{lemma}\label{se4-S2SY}
$
		\sum_{\pi\in U}S(\pi)^2
		=\sum_{\lambda\in L}(d_\lambda(G)-1)\alpha(\lambda)^2+\varphi(\kappa^+)^2
		=\sum_{\pi\in U}S(\pi) Y(\pi).
$
\end{lemma}

\begin{proof}
Let $X=S$ or $X=Y$. 
By (\ref{eq6-32}), 
\eqref{eq:flow-neighbours} and (\ref{eq6-31-1}), we have 
\aln{}{
 \sum_{\pi\in U}S(\pi) X(\pi)
 &=\sum_{\pi\in U}X(\pi)\sum_{\lambda\in N(\pi)}\alpha(\lambda)\nonumber\\
&   =\sum_{\lambda\in L}\alpha(\lambda)\sum_{\pi\in N(\lambda)}X(\pi)\nonumber\\
 &=\sum_{\lambda\in L}\alpha(\lambda)\left((d_\lambda(G)-1)\alpha(\lambda)-\varphi(\kappa^+)\right)\nonumber\\
 &=\sum_{\lambda\in L}(d_\lambda(G)-1)\alpha(\lambda)^2-\varphi(\kappa^+)\sum_{\lambda\in L}\alpha(\lambda)\nonumber\\
&   =\sum_{\lambda\in L}(d_\lambda(G)-1)\alpha(\lambda)^2+\varphi(\kappa^+)^2.\nonumber
}
Taking $X=S$ and $X=Y$ in turn gives Lemma \ref{se4-S2SY}.
\end{proof}

We now present the main result of this subsection.
	\begin{lemma}
		\label{se4-5-l2}
		For each $\kappa\in \mathcal O_{k-1}(G)$,
		$
		Z(\kappa^+)-\beta(\kappa)
		=\sum\limits_{\pi\in U}(Y(\pi)-S(\pi))^2\ge0.
		$
	\end{lemma}

\begin{proof}

	Let $\kappa$ be a 
	fixed element 
	in $\mathcal O_{k-1}(G)$.
	We claim that $
U\cap \C_{k+1}(G)
 =\{\pi:\kappa^+\to\pi\}.
 $

Suppose that $\pi\in U\cap \C_{k+1}(G)$.
Since $\kappa\le\pi$ and the ends of $e_0$ lie in the same component of $G_\pi$, it is clear that $\kappa^+\le\pi$.
Then $\kappa^+\to\pi$ follows from the fact that $c(G_\pi)=n-k-1=c(G_{\kappa^+})-1$.
Conversely, if $\kappa^+\to\pi$, then $\kappa\le\kappa^+\le\pi$ and $\pi\in \C_{k+1}(G)$.
Thus, 
$U\cap \C_{k+1}(G)
=\{\pi:\kappa^+\to\pi\}
$.

Now we express $Z(\kappa^+)$ and $\beta(\kappa)$
in terms of the above labellings.
(\ref{se4-3-e2}) and (\ref{eq6-32}) together imply that
\aln{eq6-39}
{
 Z(\kappa^+)
 =\sum_{
 \pi:\, \kappa^+\to\pi
 }
 (\varphi(\pi)-\varphi(\kappa^+))^2-\varphi(\kappa^+)^2=\sum_{\pi\in U\cap \C_{k+1}(G)}Y(\pi)^2-\varphi(\kappa^+)^2.
}
Similarly, by \eqref{eq:flow-B}, (\ref{eq6-32}) and the definitions of $L$ and $U$,
\aln{eq6-40}{
 \beta(\kappa)&=
 	\sum_{
 \lambda:\, 
 	\lambda\in\mathcal O_k(G)
 	\atop 
 \kappa\to\lambda
 	}
 	(d_\lambda(G)-1)\left(\phi(\lambda)-\phi(\kappa)\right)^2
 	-\sum_{
 		\pi:\,	\pi\in\mathcal O_{k+1}(G)
 		 \atop
 \kappa\le\pi
 	}
 	\left(\phi(\pi)-\phi(\kappa)\right)^2\nonumber\\
 &=\sum_{\lambda\in L}(d_\lambda(G)-1)(\phi(\lambda)-\phi(\kappa))^2
   -\sum_{\pi\in U\cap\O_{k+1}(G)}(\phi(\pi)-\phi(\kappa))^2\nonumber\\
   &=\sum_{\lambda\in L}(d_\lambda(G)-1)\alpha(\lambda)^2
    -\sum_{\pi\in U\cap\O_{k+1}(G)}Y(\pi)^2.
}
Then (\ref{eq6-39}), (\ref{eq6-40}) and Lemma \ref{se4-S2SY} together yield
\aln{}{
 Z(\kappa^+)-\beta(\kappa)
 &=\sum_{\pi\in U\cap \C_{k+1}(G)}Y(\pi)^2-\varphi(\kappa^+)^2-\sum_{\lambda\in L}(d_\lambda(G)-1)\alpha(\lambda)^2
     +\sum_{\pi\in U\cap\O_{k+1}(G)}Y(\pi)^2\nonumber\\
 &=\sum_{\pi\in U}Y(\pi)^2
   -\left(\sum_{\lambda\in L}(d_\lambda(G)-1)\alpha(\lambda)^2+\varphi(\kappa^+)^2\right)\nonumber\\
 &=\sum_{\pi\in U}Y(\pi)^2-2\sum_{\pi\in U}S(\pi) Y(\pi)
   +\sum_{\pi\in U}S(\pi)^2\nonumber\\
 &
   =\sum_{\pi\in U}(Y(\pi)-S(\pi))^2\nonumber\\
   &\ge0.\nonumber\qedhere
}
\end{proof}


Lemmas~\ref{lem12} and~\ref{se4-5-l2} together complete the induction step, thereby establishing Proposition~\ref{lem:rank}. 
Combining Proposition~\ref{lem:rank} with Lemma~\ref{lem9} and the inequalities $b_{0}(G)^2>b_{-1}(G)b_{1}(G)$ and $b_{R(G)-1}(G)^2>b_{R(G)-2}(G)b_{R(G)}(G)$, we obtain the hypothesis of Proposition~\ref{pr:reduc}. Hence Theorem~\ref{thm:main} follows.

\medskip
\noindent\textbf{Declaration on the use of AI:}
During the preparation of this work, the authors used AI systems to assist in exploring potential approaches to the proof of Theorem~\ref{thm:main}. All AI-generated suggestions were
verified and refined by the authors, who take full responsibility for the correctness and originality of the paper.

\noindent {\bf Data availability statement}:  Not applicable.


\end{document}